\pdfoutput=1

\documentclass[11pt]{amsart}

\usepackage{fullpage}
\usepackage{amsmath}
\usepackage{accents}
\usepackage{amsthm}
\usepackage{amssymb}
\usepackage[hidelinks]{hyperref}
\usepackage{cleveref}
\usepackage{textcomp}
\usepackage{enumitem}
\usepackage{graphicx}
\usepackage{caption}
\usepackage{subcaption}
\usepackage{float}
\usepackage{verbatim}
\usepackage{tikz}
\usepackage[section]{placeins}
\usepackage[foot]{amsaddr}

\usetikzlibrary{graphs}

\newcommand{\mbb}[1]{\mathbb{#1}}
\newcommand{\mbf}[1]{\mathbf{#1}}

\newcommand{\mc}{\mathcal}

\numberwithin{equation}{section}

\newtheorem{theorem}{Theorem}
\newtheorem{lemma}{Lemma}[section]

\newtheorem{corollary}{Corollary}[section]

\numberwithin{theorem}{section}
\numberwithin{proposition}{section}
\numberwithin{corollary}{section}

\theoremstyle{remark}

\theoremstyle{definition}
\newtheorem{definition}{Definition}[section]

\title{Maximisers for the Ratio of the First Two Non-Trivial Eigenvalues of the Neumann Laplacian on Metric Trees}
\author{Evans M. Harrell II}
\address{School of Mathematics, Georgia Institute of Technology}
\email{harrel@math.gatech.edu}
\author{Anna Maltsev}
\address{School of Mathematical Sciences, Queen Mary University of London}
\email{anna.maltsev@qmul.ac.uk}
\author{Mohammed Osman}
\address{Institute of Science and Technology Austria}
\email{mohammed.osman@ista.ac.at}
\date{}

\begin{document}

\begin{abstract}
We identify the maximum and maximisers of the ratio $\lambda_{2}(T)/\lambda_{1}(T)$ of the first two non-trivial eigenvalues of the Neumann Laplacian on a metric tree $T$ as $T$ ranges over all metric trees with at most $M$ edges. The maximisers are so-called ``double stars" consisting of two stars whose centres are connected by an edge. The proof is based on a surgery argument.
\end{abstract}

\maketitle

\section{Introduction}

Since the dawn of quantum-graph theory in \cite{KS97,KS99,Nic87,Roth84} etc., questions about the spectrum of the Laplacian on metric graphs have played a central role.  As a more developed subject, spectral geometry has been a source of conjectures and techniques about the eigenvalues of quantum graphs.  For example, a classical problem in spectral geometry concerns the ratio of the first two non-trivial eigenvalues of the Laplacian $\Delta$ on a bounded domain. A well-known result of Payne--P\'{o}lya--Weinberger \cite{payne_ratio_1955} states that, for any planar bounded domain $\Omega\subset\mbb{R}^{2}$, we have
\begin{align}
	\frac{\lambda^{D}_{1}(\Omega)}{\lambda^{D}_{0}(\Omega)}&\leq3,
\end{align}
where $\lambda_{0}^{D}(\Omega)<\lambda^{D}_{1}(\Omega)\leq\cdots$ are the eigenvalues of the Dirichlet Laplacian on $\Omega$. They conjectured that the unique maximisers are balls $B^{n}$ in any dimension $n$, which was proved by Ashbaugh--Benguria \cite{ashbaugh_proof_1991}. Explicitly,
\begin{align}
	\frac{\lambda^{D}_{1}(\Omega)}{\lambda^{D}_{0}(\Omega)}&\leq\frac{\lambda^{D}_{1}(B^{n})}{\lambda_{0}^{D}(B^{n})}=\frac{j^{2}_{n/2,1}}{j^{2}_{n/2-1,1}},\label{eq:ab}
\end{align} 
where $j_{\nu,q}$ is the $q$-th positive zero of the Bessel function of the first kind of order $\nu$. There is no comparably general bound for the ratio of the first two non-trivial Neumann eigenvalues, which can be made arbitrarily large. Restricting to convex domains, however, Ashbaugh--Benguria \cite{ashbaugh_universal_1993} conjectured that
\begin{align}
	\frac{\lambda^{N}_{2}(\Omega)}{\lambda^{N}_{1}(\Omega)}&\leq4.\label{eq:tang}
\end{align}
This has very recently been proven by Tang--Zhang \cite{tang_sharp_2026}.

These questions can also be formulated for the Laplacian on metric graphs, i.e. graphs where each edge $e$ is assigned an interval of length $l_{e}$. For a graph $G$, one can consider the space of square-integrable functions $L^{2}(G):=\oplus_{e}L^{2}([0,l_{e}])$ and the corresponding Sobolev space $H^{1}(G)$ of continuous functions in $\oplus_{e}H^{1}([0,l_{e}])$. The Laplacian $\Delta$ acts on edges by
\begin{align}
	\Delta\psi(x)&=\psi''(x),\qquad x\in(0,l_{e}).
\end{align}
To construct a self-adjoint operator, we impose conditions prescribing how the function and its derivative behave at vertices. One well-studied family of vertex conditions are the Robin conditions. If $\psi^{(v,w)}$ denotes the restriction of $\psi$ to the edge $(v,w)$, we require that
\begin{align}
	\psi^{(v,w)}(w)&=\psi^{(v',w)}(w),\qquad v,v'\sim w,\\
	\sum_{v\sim w}\partial\psi^{(v,w)}(w)&=\alpha_{w}\psi^{(v,w)}(w),
\end{align}
where $v\sim w$ means that $v$ and $w$ are connected by an edge and $\partial \psi^{(v,w)}(w)$ is the derivative oriented away from $w$. Here $\alpha_{w}$ is the Robin parameter, with $\alpha_{w}=0$ and $\alpha_{w}=\infty$ corresponding to Neumann and Dirichlet conditions respectively. A metric graph with a self-adjoint operator is also called a quantum graph, following Kottos and Smilansky \cite{KS97}.

There has been extensive work on the spectral geometry of metric graphs, including upper/lower bounds on eigenvalues \cite{friedlander_extremal_2005,Roh_2016} and bounds on the spectral gap \cite{KKMM_2016,bandlevy_gap_2017}. The question of eigenvalue ratios was recently considered in \cite{HJK2026}, where an analogue of \eqref{eq:ab} is proven. More specifically, they considered the ratio
\begin{align}
	r_{D}(T)&:=\frac{\lambda^{D}_{1}(T)}{\lambda_{0}^{D}(T)},
\end{align}
where $0<\lambda^{D}_{0}(T)\leq\lambda^{D}_{1}(T)\leq\cdots$ are the eigenvalues of the tree $T$ with Dirichlet conditions at the endpoints of leaves (such a tree is called a Dirichlet tree). Note that $\lambda^{D}(G)>0$ for any connected graph with at least one Dirichlet vertex. The result in \cite[Theorem 1.2]{HJK2026} states that, for any Dirichlet tree $T$, we have
\begin{align}
	r_{D}(T)&\leq4,
\end{align}
with equality if and only if $T$ is an interval or an equilateral star.

In this paper, we study the analogue of \eqref{eq:tang}. Let $\mc{T}(M)$ denote the set of metric trees with at most $M$ edges and Neumann conditions at every vertex, including at the endpoints of leaves.  For a tree $T\in\mc{T}(M)$, let $0=\lambda_{0}(T)<\lambda_{1}(T)\leq\lambda_{2}(T)\leq\cdots$ be its eigenvalues. We want to find the trees $T_{*}\in\mc{T}(M)$ that maximise the fundamental eigenvalue ratio
\begin{align}
    r_{N}(T)&:=\frac{\lambda^{N}_{2}(T)}{\lambda^{N}_{1}(T)}.
\end{align}
Observe that $r_{N}(T)$ is unchanged by uniform scaling, so we do not need to impose a condition on the metric length of the graph.
\medskip

\noindent

The following subsets of $\mc{T}(M)$ will be relevant to us.
\begin{definition}\label{def:bristledchain}
A \textbf{star chain} (or \textbf{walk of fame}) is a tree consisting of a chain of vertices with zero or more leaves at each chain vertex. We denote the set of star chains with at most $M$ edges by $\mathcal{SC}(M)$.
\end{definition}
\begin{definition}\label{def:doublestar}
A \textbf{double star} is a star chain with two chain vertices. We denote the set of double stars with at most $M$ edges by $\mathcal{DS}(M)$.
\end{definition}
\begin{definition}\label{def:balanceddoublestar}
A \textbf{balanced double star} with $M$ edges is a double star with $\lceil(M-1)/2\rceil$ leaves at one of the chain vertices and such that all leaves are of the same length, equal to one half the length of the edge between the star centres. We denote the set of balanced double stars with $M$ edges by $\mathcal{BDS}(M)$.
\end{definition}
Note the inclusions $\mc{BDS}(M)\subset\mc{DS}(M)\subset\mc{SC}(M)\subset\mc{T}(M)$. Throughout the paper all vertices either have degree 1 or degree at least 3, since the Neumann condition at a vertex of degree 2 is simply continuity of the derivative.

Our main result is that balanced double stars maximise the ratio $r_{N}(T)$.
\begin{theorem}\label{thm}
Let $M\geq5$. Then
\begin{align}
	r_{N}(T)&\leq\frac{\pi^{2}}{4}\Biggl(\tan^{-1}\Biggl(\sqrt{\frac{M+1}{2\lfloor(M-1)/2\rfloor\lceil(M-1)/2\rceil+M-1}}\Biggr)\Biggr)^{-2},\label{eq:thm}
\end{align}
with equality if and only if $T\in\mathcal{BDS}(M)$.
\end{theorem}
If $M=2m-1$, then \eqref{eq:thm} becomes
\begin{align}
	r_{N}(T)&\leq\frac{\pi^{2}}{4}\Biggl(\tan^{-1}\Biggl(\frac{1}{\sqrt{m-1}}\Biggr)\Biggr)^{-2},
\end{align}
while if $M=2m$ we have
\begin{align}
	r_{N}(T)&\leq\frac{\pi^{2}}{4}\Biggl(\tan^{-1}\Biggl(\sqrt{\frac{2m+1}{2m^{2}-1}}\Biggr)\Biggr)^{-2}.
\end{align}
Note that 
\begin{align}
	\max_{T\in\mc{T}(M)}r_{N}(T)&\sim \frac{\pi^{2}M}{8}
\end{align}
for $M\gg1$, in contrast to the ratio of the first two eigenvalues of Dirichlet trees, which is bounded above uniformly in $M$. This mirrors the problem on domains, where the Dirichlet ratio is universally bounded but the Neumann ratio is not (unless one requires convexity of the domain). Note also that the case $M\leq 4$ is trivial since the only trees with 3 or 4 edges are stars and there is no tree with 2 edges (recall our convention that no vertices have degree 2).
\medskip
\paragraph{\textbf{Proof Outline}}
As in \cite{HJK2026}, the proof is based on surgery. We want to find a sequence of local transformations that bring a general tree $T$ into a double star while increasing $r(T)$. We do this in two stages. First, we successively replace pendant stars by equilateral leaves while showing that $r(T)$ is non-decreasing, until we are left with a star chain. To do this we compare two stars $S_{1}(\alpha)$ and $S_{2}(\alpha)$, where $S_{1}(\alpha)$ has a Robin parameter $\alpha$ at the endpoint of a leaf, and $S_{2}(\alpha)$ has the same Robin parameter at the central vertex (all other vertices have Neumann conditions for both $S_{1}$ and $S_{2}$). By choosing $S_{2}$ to be equilateral with common edge length such that
\begin{align}
	\lambda_{0}(S_{1}(\alpha))=\lambda_{0}(S_{2}(\alpha)),
\end{align}
we deduce that
\begin{align}
	\lambda_{0}(S_{1}(\beta))>\lambda_{0}(S_{2}(\beta))
\end{align}
for all $\beta\in(0,\alpha)$. This is the content of Lemmas \ref{lem:collapse} and \ref{lem:collapse2}. With this bound we can use a general surgery principle due to Berkolaiko--Kennedy--Kurasov--Mugnolo \cite{berkolaiko_surgery_2019} to show that replacing the pendant star with leaves reduces $\lambda_{1}(T)$. By a min-max argument, we show that $\lambda_{2}(T)$ is preserved and hence $r(T)$ decreases.

Once we have a star chain, we delete leaves at vertices in the interior of the chain while lengthening edges between chain vertices and adding leaves at the left- and right-most vertices. The amount by which we lengthen edges is determined by the requirement that we preserve an eigenfunction corresponding to $\lambda_{2}$. By a direct calculation, we show that this procedure reduces $\lambda_{1}$. Although it is a priori possible that we might introduce a new eigenvalue in between the old $\lambda_{1}$ and $\lambda_{2}$, we know that at the end of this procedure we have a double star for which $\lambda_{1}$ has been reduced and $\lambda_{2}$ is the same as the original. Once we have reduced to double stars, we can explicitly compute $\lambda_{1}$ and $\lambda_{2}$ to show that the balanced double star maximises $r(T)$. 

The fact that we are dealing with Neumann trees rather than Dirichlet trees as in \cite{HJK2026} brings the additional complication that $\lambda_{2}$ is multiple and its corresponding eigenfunctions vanish at at least two points. Before carrying out the surgery we therefore make some structural observations about the zeros of the relevant eigenfunctions, using a combination of min-max and perturbation arguments.

The rest of the paper is structured as follows. In Section \ref{sec:2} we compare two stars with Robin parameters at different vertices and deduce an ordering of respective ground states. In Section \ref{sec:3} we show that maximisers are star chains by successively replacing pendant stars with leaves. In Section \ref{sec:4} we reduce star chains to double stars with the second surgery outlined above. Finally, in Section \ref{sec:5} we proof Theorem \ref{thm} by a computation for double stars.

\section{Star to Leaves Transform}\label{sec:2}
In this section we introduce our main tools which will be used to transform pendant stars into leaves. Let $S_{1}(\alpha;\mbf{l})$ be a star with $n$ edges whose lengths are given by $\mbf{l}\in\mbb{R}^{n}_{+}$, with Robin parameter $\alpha$ at a boundary vertex and Neumann conditions at all other vertices.  Let $S_{2}(\alpha;l)$ be an equilateral star with $n$ edges of length $l$, with Robin parameter $\alpha$ at the central vertex and Neumann conditions at all other vertices. The following lemma tells us that we can find an $l$ such that $S_{1}$ and $S_{2}$ have the same ground state eigenvalue while $S_{2}$ has a greater total length.
\begin{lemma}\label{lem:length}
Let $\alpha>0$ and $\mbf{l}\in\mbb{R}^{n}_{+}$. Then there is an $l>0$ such that
\begin{align}
	\lambda_{0}(S_{1}(\alpha;\mbf{l}))&=\lambda_{0}(S_{2}(\alpha;l)).\label{eq:length1}
\end{align}
Moreover, $l$ satisfies
\begin{align}
	l>\frac{1}{n}\sum_{i=1}^{n}l_{i}.\label{eq:length2}
\end{align}
\end{lemma}
\begin{proof}
The ground state of $S_{2}(\alpha;l)$ is $k^{2}$, where $k\equiv k(\alpha)$ solves
\begin{align}
	k\tan(kl)&=\frac{\alpha}{n}.\label{eq:characteristic1}
\end{align}
For a fixed $k$, the function $f:\mbb{R}_{+}\to\mbb{R}$ given by $f(l)=k\tan(kl)$ is surjective, and hence there is an $l>0$ satisfying \eqref{eq:length1}.

To prove \eqref{eq:length2}, let $k=\sqrt{\lambda_{0}}$ and
\begin{align}
	\phi_{1}(x)&=a_{1}\cos(k(l_{1}-x)-\theta),\\
	\phi_{i}(x)&=a_{i}\cos(k(l_{i}-x)),\qquad i=2,...,n,
\end{align}
be the pieces of the ground state on the edges, where $i=1$ corresponds to the edge with the Robin condition at the boundary vertex and $x=0$ corresponds to the central vertex. Continuity and the Neumann condition at the centre lead to
\begin{align}
	a_{1}\cos(kl_{1}-\theta)&=a_{i}\cos(kl_{i}),\qquad i=2,...,n,\\
	a_{1}\sin(kl_{1}-\theta)+\sum_{i\geq2}a_{i}\sin(kl_{i})&=0,
\end{align}
while the Robin condition at the boundary of the first edge leads to
\begin{align}
	\tan\theta&=\frac{\alpha}{k}.
\end{align}
Eliminating $a_{i}$ and dividing through by $a_{1}$ we obtain
\begin{align}
	0&=\tan(kl_{1}-\theta)+\sum_{i\geq2}\tan(kl_{i})\\
	&=\frac{\tan(kl_{1})-\frac{\alpha}{k}}{1+\frac{\alpha}{k}\tan(kl_{1})}+\sum_{i\geq2}\tan(kl_{i})
\end{align}
Using $\alpha/k=n\tan(kl)$ from \eqref{eq:characteristic1}, we obtain
\begin{align}
	\tan(kl)&=\frac{\frac{1}{n}\sum_{i=1}^{n}\tan(kl_{i})}{1-\tan(kl_{1})\sum_{i=2}^{n}\tan(kl_{i})}.\label{eq:l}
\end{align}
Since $\alpha>0$, the denominator on the right-hand side is positive. Since $k$ corresponds to the ground state, we also have $0<kl_{i}<\pi/2,\,i=1,...,n$. Thus
\begin{align}
	\tan(kl)&>\frac{1}{n}\sum_{i=1}^{n}\tan(kl_{i})\geq\tan\Bigl(\frac{1}{n}\sum_{i=1}^{n}kl_{i}\Bigr),
\end{align}
where the second inequality follows from convexity of $\tan(x)$ on $[0,\pi/2]$. This implies \eqref{eq:length2}.
\end{proof}
The fact that the total length of $S_{2}(\alpha;l)$ is larger than that of $S_{1}(\alpha;\mbf{l})$ can be explained by the following heuristic. The minimum of the eigenfunction occurs at the vertex with the Robin condition. For $S_{2}$, this is at the centre. Thus, along any leaf, the eigenfunction for $S_{2}$ increases from a lower value relative to its maximum compared with that for $S_{1}$. Since the eigenvalues are the same, the edges in $S_{2}$ must be longer for this to be possible. In other words, on edges with a Neumann boundary, both eigenfunctions trace out the graph of $\cos(kx)$, but the eigenfunction of $S_{2}$ must trace out a larger segment.

Using the fact that the total length of $S_{2}$ is greater than $S_{1}$, the following lemma shows that the ground state of $S_{2}(\beta;l)$ is smaller than that of $S_{1}(\beta;\mbf{l})$ when $\beta\in(0,\alpha)$.
\begin{lemma}\label{lem:collapse}
Let $\alpha_{1}<\alpha_{2}$. Let $l>0$ be such that
\begin{align}
    \lambda_{0}(S_{1}(\alpha_{2};\mbf{l}))&=\lambda_{0}(S_{2}(\alpha_{2};l)).\label{eq:cond1}
\end{align}
Then
\begin{align}
    \lambda_{0}(S_{1}(\alpha_{1};\mbf{l}))&>\lambda_{0}(S_{2}(\alpha_{1};l)).\label{eq:cond2}
\end{align}
\end{lemma}
\begin{proof}
Let $S_{1}(\alpha)\equiv S_{1}(\alpha;\mbf{l})$, $S_{2}(\alpha)\equiv S_{2}(\alpha;l)$ and $g_{i}(\alpha):=\lambda_{0}(S_{i}(\alpha))$. We need to show that for this $l$ \eqref{eq:cond2} is true. This will follow from two claims:
\begin{enumerate}[label=(\roman*)]
\item $g_{1}(\alpha)\neq g_{2}(\alpha)$ for all $\alpha\in(0,\alpha_{2})$;
\item $g'_{1}(0)>g'_{2}(0)$.
\end{enumerate}
If these claims are true, then $g_{1}(\alpha)>g_{2}(\alpha)$ for all $\alpha\in(0,\alpha_{2})$, and in particular for $\alpha=\alpha_{1}$.

Claim (i) will follow if we can show that the function $k\mapsto l(k)$ determined by \eqref{eq:l} is monotonically increasing in the interval $[0,k_{max}]$, where $k_{max}\in[0,\pi/2]$ is such that
\begin{align}
	\tan(k_{max}l_{1})\sum_{i\geq2}\tan(k_{max}l_{i})&=1.
\end{align}
The function $l(k)$ is given explicitly by
\begin{align}
	l(k)&=\frac{1}{k}\tan^{-1}\Biggl(\frac{1}{n}\frac{\sum_{i=1}^{n}\tan(kl_{i})}{1-\tan(kl_{1})\sum_{i=2}^{n}\tan(kl_{i})}\Biggr).\label{eq:l2}
\end{align}
It is sufficient to show that $\tilde{l}(k)$, determined by
\begin{align}
	\tan(k\tilde{l}(k))&:=\frac{1}{n}\sum_{i=1}^{n}\tan(kl_{i}),\label{eq:l3}
\end{align}
is increasing in $[0,k_{max}]$, since the argument of $\tan^{-1}$ in \eqref{eq:l2} grows faster than the right-hand side of \eqref{eq:l3}. Let $a_{2p-1},\,p=1,2,...$ be the Taylor coefficients of $\tan(x)$ and 
\begin{align}
	m_{p}&:=\Biggl(\frac{1}{n}\sum_{i=1}^{n}l_{i}^{p}\Biggr)^{1/p},\quad m_{\infty}:=\max_{i}l_{i}.
\end{align}
Then \eqref{eq:l3} is equivalent to
\begin{align}
	\sum_{p=1}^{\infty}a_{2p-1}(m^{2p-1}_{2p-1}-\tilde{l}^{2p-1}(k))k^{2p-1}&=0.
\end{align}
Note that the radius of convergence of $\tan(x)$ is $\pi/2$ so the above sum converges for all $k\in[0,k_{max}]$. Assume that $\tilde{l}(k)$ is not injective, i.e. there are $k_{1}<k_{2}$ such that $\tilde{l}(k_{1})=\tilde{l}(k_{2})=:l$. Since $\tilde{l}(k)\in[m_{1},m_{\infty}]$ and $m_{p}\leq m_{p+1}$, there is a $q\geq1$ such that $l>m_{p}$ for $p=1,...,q$ and $l\leq m_{p}$ for $p=q+1,q+2,...,$. Thus we have
\begin{align}
	\sum_{p=q+1}^{\infty}a_{2p-1}(m^{2p-1}_{2p-1}-l^{2p-1})k^{2p-1}-\sum_{p=1}^{q}a_{2p-1}(l^{2p-1}-m^{2p-1}_{2p-1})k^{2p-1}&=0\label{eq:l4}
\end{align}
for $k=k_{1},k_{2}$. However, by \cite[Lemma 7]{yang_double_2014}, \eqref{eq:l4} has a unique solution in $(0,\pi/2m_{\infty})$, so we must have $k_{1}=0$. The argument of \cite[Lemma 7]{yang_double_2014} proceeds by observing that the $q$-th derivative of \eqref{eq:l4} is positive so the $q-1$-th derivative has a unique zero, and then repeating this argument to deduce that the $p$-th derivative for $p=0,...,q-1$ changes from strictly decreasing to strictly increasing at a unique point. This implies that $\tilde{l}(k_{2})=\tilde{l}(0)=m_{1}$, which is not possible for $k_{2}>0$ (the left-hand side of \eqref{eq:l3} will be strictly smaller than the right-hand side). Thus $\tilde{l}(k)$ is injective and hence increasing (since $\tilde{l}(0)=m_{1}<m_{\infty}=\tilde{l}(\pi/2m_{\infty})$).

To prove claim (ii), we start from the formula
\begin{align}
	g'_{i}(\alpha)&=|\psi_{i}(v)|^{2},
\end{align}
where $\psi_{i}$ is the normalised eigenfunction of $S_{i}$ corresponding to the ground state and $v$ is the vertex at which the Robin condition holds with parameter $\alpha$. At $\alpha=0$, the ground state is a constant, and so the normalised eigenfunction satisfies
\begin{align}
	|\psi_{i}(v)|&=\frac{1}{\sqrt{L_{i}}},
\end{align}
where $L_{i}$ is the total length of $S_{i}$. By \eqref{eq:length2}, we have $L_{1}<L_{2}$, so that $g'_{1}(0)=L^{-1}_{1}> L^{-1}_{2}=g'_{2}(0)$.
\end{proof}

This lemma will allow us to replace pendant stars in a general $T$ with leaves. However, in certain circumstances, doing so increases the number of edges by 1. Thus we need the following variant which compares a star with another with one fewer edge. Let $S_{n}(\alpha;l_{1},l_{2})$ denote the star with 1 edge of length $l_{1}$ and $n-1$ edges of length $l_{2}$, where the boundary vertex of the edge of length $l_{1}$ has Robin parameter $\alpha$. Let $\tilde{S}_{n-1}(\alpha;l)$ denote the star with $n-1$ edges of length $l$ and Robin parameter $\alpha$ at the vertex.
\begin{lemma}\label{lem:collapse2}
Let $0<\alpha_{1}<\alpha_{2}\leq\infty$. Then there is an $l>0$ such that
\begin{align}
	\lambda_{0}(S_{n}(\alpha_{2};l_{1},l_{2})&=\lambda_{0}(\tilde{S}_{n-1}(\alpha_{2};l)),\label{eq:collapse21}\\
	\lambda_{0}(S_{n}(\alpha_{1};l_{1},l_{2})&>\lambda_{0}(\tilde{S}_{n-1}(\alpha_{1};l)).\label{eq:collapse22}
\end{align}
\end{lemma}
\begin{proof}
Let $k(\alpha)=\sqrt{\lambda_{0}(S_{n}(\alpha;l_{1},l_{2}))}$. From the proof of Lemma \ref{lem:length}, $k(\alpha)$ is determined by the solution to
\begin{align}
	\frac{\tan(kl_{1})+(n-1)\tan(kl_{2})}{1-(n-1)\tan(kl_{1})\tan(kl_{2})}&=\frac{\alpha}{k}.
\end{align}
We can view this equation as determining the $l_{2}\equiv l_{2}(l_{1};k)$ required for a given solution $k$. Differentiating with respect to $l_{1}$ while keeping $k$ fixed, we obtain
\begin{align}
	\frac{\partial l_{2}(l_{1};k)}{\partial l_{1}}&=-\frac{1+(n-1)^{2}\tan^{2}(kl_{2})}{(n-1)(1+\tan^{2}(kl_{2}))}.
\end{align}
This means that if we want to preserve the ground state while decreasing $l_{1}$ then $l_{2}$ must increase. Since $k(\alpha)$ is a decreasing function of $\alpha$, we have
\begin{align}
	-\frac{\partial l_{2}(l_{1};k(\alpha_{1}))}{\partial l_{1}}<-\frac{\partial l_{2}(l_{1};k(\alpha_{2})}{\partial l_{1}}.\label{eq:collapse23}
\end{align}
In other words, if we decrease $l_{1}$, then the length $l_{2}$ required to keep $\lambda_{0}(S_{n}(\alpha_{1};l_{1},l_{2}))$ fixed is less than that required to fix $\lambda_{0}(S_{n}(\alpha_{2};l_{1},l_{2}))$. 

Now consider the path
\begin{align}
	[0,l_{1}]\ni t\mapsto(\mu_{1}(t),\mu_{2}(t)),
\end{align}
where
\begin{align}
	\mu_{i}(t)&=\lambda_{0}(S_{n}(\alpha_{i};l_{1}(t),l_{2}(t);k(\alpha_{2}))),
\end{align}
and
\begin{align}
	l_{1}(t)&=l_{1}-t,\\
	l_{2}(t)&=l_{2}(l_{1}(t);k(\alpha_{2})).
\end{align}
Note that second length is equal to $l_{2}(t)$ for both $\mu_{1}(t)$ and $\mu_{2}(t)$. By \eqref{eq:collapse23}, $\mu_{1}(t)$ is strictly decreasing while $\mu_{2}(t)$ is fixed. We have
\begin{align}
	\lambda_{0}(S_{n}(\alpha_{1};l_{1},l_{2})&=\mu_{1}(0)<\mu_{1}(l_{1})=\lambda_{0}(\tilde{S}_{n-1}(\alpha_{1};l)),
\end{align}
 and
 \begin{align}
 	\lambda_{0}(S_{n}(\alpha_{2};l_{1},l_{2})&=\mu_{2}(t)=\lambda_{0}(\tilde{S}_{n-1}(\alpha_{2};l)).
\end{align}
which give \eqref{eq:collapse21} and \eqref{eq:collapse22}.
\end{proof}

\section{Trees to Star Chains}\label{sec:3}
In this section we use Lemmas \ref{lem:collapse} and \ref{lem:collapse2} to perform a series of surgeries that will reduce a general tree to a star chain. In order to carry this out, we first need to understand some structural properties of eigenfunctions corresponding to $\lambda_{1}(T)$ and $\lambda_{2}(T)$. We recall the notion of degenerate eigenfunctions from \cite{schapotschnikow_eigenvalue_2006}.
\begin{definition}
An eigenfunction is \textit{degenerate} if it vanishes at an internal vertex of degree $d\geq3$. The corresponding eigenvalue is also called degenerate.
\end{definition}
Note that a degenerate eigenvalue can still be simple, i.e. degenerate in this context does not mean multiple. We have the following result.
\begin{lemma}[Lemma 1.3 in \cite{schapotschnikow_eigenvalue_2006}]\label{lem:schapotschnikow}
\begin{enumerate}[label=(\roman*)]
\item Degenerate eigenfunctions vanish along entire edges unless the eigenvalue is multiple.\label{lem:schapotschnikow1}
\item Non-degenerate eigenvalues are simple. Non-degenerate eigenfunctions belong to non-degenerate eigenvalues.\label{lem:schapotschnikow2}
\item If the eigenvalue has multiplicity $m$, then for each boundary edge at least $m-1$ linearly independent eigenfunctions vanish on it.\label{lem:schapotschnikow3}
\end{enumerate}
\end{lemma}
The proof of the first statement leads to the following.
\begin{lemma}
If an eigenvalue is simple, then for every vertex $v$ at which the corresponding eigenfunction vanishes, it must vanish identically on at least $d(v)-2$ edges incident to $v$, where $d(v)$ is the degree of $v$.
\end{lemma}
\begin{proof}
Let $\psi$ be the corresponding eigenvector and $\psi_{i},\,i=1,...,d(v)$ its restriction to the subtrees incident to $v$. Let $x=(\psi'_{1}(0),...,\psi'_{d(v)}(0))^{T}$ be the vector of derivatives at $v$. Then the Neumann condition
\begin{align}
	\sum_{i=1}^{d(v)}x_{i}&=0
\end{align}
defines a hyperplane with dimension $d(v)-z-1$, where $z=\{i:x_{i}=0\}$. If $z<d(v)-2$, then this hyperplane has dimension at least 2 and so there is a vector $y$ linearly independent of $x$ such that
\begin{align}
	\sum_{i=1}^{d(v)}y_{i}&=0.
\end{align}
Define
\begin{align}
	\phi_{i}&=\frac{y_{i}}{x_{i}}\psi_{i}
\end{align}
and set $\phi=\phi_{i}$ on the subtrees incident to $v$. Then $\phi$ is an eigenfunction linearly independent of $\psi$ with the same eigenvalue, which is a contradiction. 
\end{proof}

Let $T$ be a Neumann tree and $0=\lambda_{0}(T)<\lambda_{1}(T)\leq\cdots$ be its eigenvalues. To maximise 
\begin{align}
	r(T)&=\frac{\lambda_{2}(T)}{\lambda_{1}(T)}
\end{align}
over trees with at most $M$ edges, it is clearly sufficient to consider the subset of trees for which $\lambda_{1}(T)$ is simple, with eigenfunction $\psi^{T}_{1}$. Moreover, we assume the following:

\begin{enumerate}[label=(\textbf{A})]
\item there is no edge on which $\psi^{T}_{1}$ and all eigenfunctions corresponding to $\lambda_{2}(T)$ vanish identically.\label{assumption}
\end{enumerate}

Indeed, if there were such an edge, then we could shrink its length to 0 without changing $\lambda_{1}(T)$ or $\lambda_{2}(T)$, leaving us with a tree with one fewer edge but the same value of $r(T)$. We will remove this assumption at the end, once we have shown that the maximisers have the largest possible number of edges.

The next three lemmas state some basic properties of eigenfunctions that follow from Lemma \ref{lem:schapotschnikow} and the assumption that $T$ is a maximiser.
\begin{lemma}\label{lem:psi2edge}
Let $T$ be a maximiser of $r(T)$ satisfying \textup{\ref{assumption}}. Then for every edge $e\in T$ there is an eigenfunction corresponding to $\lambda_{2}(T)$ that does not vanish identically on $e$.
\end{lemma}
\begin{proof}
If all eigenfunctions corresponding to $\lambda_{2}(T)$ vanish identically on $e$, then by lengthening $e$ we reduce $\lambda_{1}(T)$ while keeping $\lambda_{2}(T)$ fixed, which contradicts the maximality of $T$.
\end{proof}

\begin{lemma}
Let $T$ be a maximiser of $r(T)$ satisfying \textup{\ref{assumption}}. Then $\psi^{T}_{1}$ is non-degenerate.
\end{lemma}
\begin{proof}
Assume that $\psi^{T}_{1}$ is degenerate. By Lemmas \ref{lem:schapotschnikow} and \ref{lem:psi2edge}, there is an edge along which $\psi^{T}_{1}$ vanishes identically while an eigenfunction corresponding to $\lambda_{2}(T)$ does not. By decreasing the length of this edge, $\lambda_{1}(T)$ does not change its value while $\lambda_{2}(T)$ is strictly increasing. We therefore have $r(T)> r(T_{0})$, where $r(T_{0})$ is the tree obtained after decreasing the length of this edge to 0, contradicting the maximality of $T$.
\end{proof}

\begin{lemma}\label{lem:signchange}
Assume that $\lambda_{2}(T)>\lambda_{1}(T)$ and that $\lambda_{1}(T)$ is simple. Let $\psi_{2}^{T}$ be an eigenfunction corresponding to $\lambda_{2}(T)$. Let $S$ be a subtree obtained by cutting $T$ at $v_{S}$, and $\psi^{S}_{i}$ denote the restriction of $\psi^{T}_{i}$ to $S$. If $\psi_{2}^{S}$ is non-zero and of constant sign, then
\begin{align}
	\frac{\partial\psi^{S}_{1}(v_{S})}{\psi^{S}_{1}(v_{S})}&<\frac{\partial\psi^{S}_{2}(v_{S})}{\psi^{S}_{2}(v_{S})}.\label{eq:signchange}
\end{align}
\end{lemma}
\begin{proof}
Let
\begin{align}
	\alpha_{i}&:=\frac{\partial\psi^{S}_{i}(v_{S})}{\psi^{S}_{i}(v_{S})}.
\end{align}
Then $\psi^{S}_{i}$ is the ground state of the tree $S^{\alpha_{i}}$ with Robin condition $\alpha_{i}$ at $v_{S}$. Since $\lambda_{2}(T)>\lambda_{1}(T)$ and the eigenvalues are increasing functions of the Robin parameter $\alpha$, we must have $\alpha_{1}<\alpha_{2}$, which is \eqref{eq:signchange}.
\end{proof}
By considering the contra-positive we obtain the following corollary.
\begin{corollary}\label{cor:signchange}
If $\psi^{S}_{1}(v_{S})=0$ and $\partial\psi^{S}_{1}(v_{S})\neq0$, then $\psi^{S}_{2}$ is either identically zero or changes sign.
\end{corollary}
\begin{proof}
If $\psi^{S}_{1}(v_{S})=0$, then the left-hand side of \eqref{eq:signchange} is infinite, so \eqref{eq:signchange} cannot hold.
\end{proof}

Henceforth we write $\psi_{1}\equiv\psi^{T}_{1}$. Since $\psi_{1}$ is non-degenerate, it has a single isolated zero in the interior of an edge, which we denote by $z_{0}$. This zero splits $T$ into two subtrees $T_{L},\,T_{R}$ on which $\psi_{1}$ has a constant sign. By Lemma \ref{lem:psi2edge}, there is an eigenfunction $\psi^{T}_{2}$ that does not vanish identically on the edge containing $z_{0}$. The following lemma shows that, if $\psi^{T}_{2}$ has a zero $z$ in $T_{L}$ or $T_{R}$, then it cannot have another zero on the subtree rooted at $z$ that does not contain $z_{0}$. 
\begin{lemma}\label{lem:psi2zeros}
Assume that $\psi^{T}_{2}$ has a zero $z$ at a vertex. Let $S$ be a subtree rooted at $z$ and not containing $z_{0}$ on which $\psi^{T}_{2}$ is not identically zero. Then $\psi^{T}_{2}$ has a constant sign on $S$.
\end{lemma}
\begin{proof}
We argue by contradiction. Assume that $\psi^{T}_{2}$ vanishes at a point of $S\setminus\{z\}$. Let $S^{\infty}$ denote the tree $S$ with Dirichlet condition at $z$, for which $\psi^{S}_{2}$ is an eigenfunction. Since $\psi^{T}_{2}$ changes sign on $S^{\infty}$, we have
\begin{align}
	\lambda_{2}(T)&>\lambda_{0}(S^{\infty}).\label{eq:psi2zeros1}
\end{align}
Moreover, since $\psi^{T}_{1}$ does not change sign on $S$ and $\psi^{T}_{1}(z)\neq0$ by assumption, $\lambda_{1}(T)$ is the ground state of $S^{\alpha}$ for some $\alpha<\infty$, so that
\begin{align}
	\lambda_{0}(S^{\infty})>\lambda_{1}(T).\label{eq:psi2zeros2}
\end{align}

Let $\chi$ denote the eigenfunction corresponding to $\lambda_{0}(S^{\infty})$ and define
\begin{align}
	\tilde{\psi}^{T}_{2}(x)&:=\begin{cases}
	\psi^{T}_{2}(x)&\quad x\in T\setminus S\\
	a\chi(x)&\quad x\in S
	\end{cases},
\end{align}
where $a$ is chosen such that $\tilde{\psi}^{T}_{2}$ satisfies the Neumann condition at $z$ (note that it is automatically continuous at $z$ since $\psi^{T}_{2}(z)=\chi(z)=0$). Let
\begin{align}
	A&=\textup{span}(1,\psi^{T}_{1},\tilde{\psi}^{T}_{2}).
\end{align}
Using \eqref{eq:psi2zeros1} and \eqref{eq:psi2zeros2}, by similar computations to those in the proof of Lemma \ref{lem:startoleaves} below, we find
\begin{align}
	(-\Delta f,f)&\leq\lambda_{2}(T)(f,f)_{T\setminus S}+\lambda_{0}(S^{\infty})(f,f)_{S}\\
	&=\lambda_{2}(T)(f,f)-(\lambda_{2}(T)-\lambda_{0}(S^{\infty}))(f,f)_{S},
\end{align}
where $(\cdot,\cdot)_{G}$ denotes the inner product on a subgraph $G$. Since $\{1_{S},\psi^{S}_{1},\chi\}$ are linearly independent (this follows from \eqref{eq:psi2zeros2}), $(f,f)_{S}=0$ if and only if $f=0$. Thus $\textup{dim}A=3$ and we obtain
\begin{align}
	\max_{f\in A}\frac{(-\Delta f,f)}{\|f\|^{2}}&<\lambda_{2}(T),
\end{align}
a contradiction.
\end{proof}

%We know from Lemma \ref{lem:psi2edge} that $\psi^{T}_{2}$ does not vanish identically on the edge containing $z_{0}$. We can strengthen this by showing that it does not vanish at $z_{0}$ itself.
%\begin{lemma}\label{lem:psi2z0}
%Let $T$ be a maximiser of $r(T)$ satisfying \ref{assumption}. Then there is a $\psi^{T}_{2}$ such that $\psi^{T}_{2}(z_{0})\neq0$.
%\end{lemma}
%\begin{proof}
%Assume for contradiction that all eigenfunctions corresponding to $\lambda_{2}(T)$ vanish at $z_{0}$. By Lemma \ref{lem:psi2edge}, at least one eigenfunction, say $\psi^{T}_{2}$, does not vanish identically on the edge $e_{0}$ containing $z_{0}$. We construct an orthonormal basis of the eigenspace corresponding to $\lambda_{2}(T)$ starting from $\psi^{T}_{2}$. Any eigenfunction that does not vanish identically at $e_{0}$ must be equal (up to a constant) to $\psi^{T}_{2}$ on $e_{0}$. Thus the basis consists of functions that either are proportional to $\psi^{T}_{2}$ on $e_{0}$ or vanish identically on $e_{0}$. Let $A$ be the space spanned by the former. By increasing the length of $e_{0}$, $\lambda_{2}(T)$ splits and the eigenvalue of functions in $A$ is reduced. If the new $\lambda_{2}$ is not simple, we can make another perturbation of an edge length (possibly different to $e_{0}$) to ensure simplicity. In this way we obtain a simple eigenvalue $\lambda_{2}$ with an eigenfunction that has at least four nodal domains (by Corollary \ref{cor:signchange}), which is not possible.  
%\end{proof}

For the surgery to follow, it will be important that we can choose a $\psi^{T}_{2}$ that does not change sign more than two times. The following lemma shows that such a choice is possible.
\begin{lemma}\label{lem:psi2z0}
Let $T$ be a maximiser of $r(T)$ satisfying \ref{assumption}. Then there is a $\psi^{T}_{2}$ such that $\psi^{T}_{2}(z_{0})\neq0$ and $\psi^{T}_{2}$ changes sign exactly twice.
\end{lemma}
\begin{proof}
Let $l_{0}$ denote the length of $e_{0}$, and $[0,1]\ni t\mapsto l_{0}(t)$ be an analytic and increasing function such that $l_{0}(0)=l_{0}$. Let $[0,1]\ni t\mapsto H(t)$ be the analytic (see \cite[Theorem 3.7]{berkolaiko_dependence_2011}) family of self-adjoint operators obtained by setting the length of $e_{0}$ equal to $l_{0}(t)$. Since (by Lemma \ref{lem:psi2edge}) there is an eigenfunction corresponding to $\lambda_{2}(T)$ that does not vanish identically on $e_{0}$, $\lambda_{2}(T)$ splits when lengthening $e_{0}$. Let $\lambda_{2}(t)$ be the second non-trivial eigenvalue of $H(t)$. By the nodal count theorem, there is an eigenfunction $\psi_{2,t}$ with at most three nodal domains. By \cite[Theorem 3.7]{berkolaiko_dependence_2011}, for sufficiently small $t>0$ there is a continuous basis of the eigenspace corresponding to all eigenvalues that result from the splitting of $\lambda_{2}(T)$. If we denote this basis by $\phi_{i,t}$, then there are coefficients $c_{i,t}$ such that
\begin{align}
	\psi_{2,t}&=\sum_{i}c_{i,t}\phi_{i,t}.
\end{align}
We claim that 
\begin{align}
	\psi_{2}&:=\sum_{i}c_{i,t}\phi_{i,0}
\end{align}
for sufficiently small $t>0$ gives us the desired function.

To prove this, let $z_{0}(t)$ denote the zero of $\psi_{1,t}$, which splits the tree into $T_{L}(t)$ and $T_{R}(t)$. By Corollary \ref{cor:signchange}, $\psi_{2,t}$ must change sign on $T_{L}(t)$ and $T_{R}(t)$. Since it has at most three nodal domains and does not vanish identically on $e_{0}$, we must therefore have $\psi_{2,t}(z_{0}(t))\neq0$. Assume without loss that $\psi_{2,t}(z_{0}(t))>0$. There is a path $P_{L}$ between $z_{0}(t)$ and $z_{L}(t)$, the latter being the unique point in $T_{L}(t)$ at which $\psi_{2,t}$ changes sign. At any vertex $v\in P_{L}$ and any subtree rooted at $v$ and disjoint from $P_{L}\setminus\{v\}$, $\psi_{2,t}$ is strictly positive. By continuity, we deduce that there is a point $z_{L}\in T_{L}$ and a path $P_{L}$ between $z_{0}$ and $z_{L}$ such that $\psi_{2}$ vanishes at $z_{L}$ and is strictly positive on any subtree rooted at $v\in P_{L}$ disjoint from $P_{L}\setminus\{v\}$. By Lemma \ref{lem:psi2zeros}, $\psi_{2}$ cannot change sign on any subtree rooted at $z_{L}$. Arguing similarly in $T_{R}$, we have proven the claim. 
\end{proof}

\begin{figure}[htbp]
\centering
\begin{tikzpicture}[
  x=1cm,y=1cm,font=\small,
  line cap=round,line join=round,
  edge/.style={line width=.7pt},
  vertex/.style={circle,fill=black,inner sep=0pt,minimum size=3.2pt},
  lab/.style={inner sep=2pt,fill=white}
]
\path[use as bounding box] (-.15,-2.12) rectangle (13.05,2.00);

% Before: the stem l_1 is one of the n edges of S.
\node at (2.7,1.78) {$T$};
\coordinate (v) at (1.6,0);
\coordinate (c) at (3.15,0);
\draw[edge] (v) -- (.55,.6) -- (.12,.6);
\draw[edge] (v) -- (.55,-.6) -- (.12,-.6);
\node at (-.05,.6) {$\cdots$};
\node at (-.05,-.6) {$\cdots$};
\node at (.62,-1.13) {unchanged};
\draw[edge] (v) -- node[above=3pt] {$l_1$} (c);
\draw[edge] (c) -- (4.55,1.05)
  node[vertex] {};
\draw[edge] (c) -- (5.05,.22)
  node[vertex] {};
\draw[edge] (c) -- (4.72,-1.05)
  node[vertex] {};
\node[lab] at (3.85,.76) {$l_2$};
\node[lab] at (4.15,.32) {$l_3$};
\node[lab] at (4.04,-.74) {$l_n$};
\node at (4.94,-.41) {$\vdots$};
\node[vertex] at (v) {};
\node[below=4pt] at (v) {$v$};
\node[vertex] at (c) {};
\draw[line width=.4pt] (1.6,-1.4) -- (1.6,-1.53)
  -- (5.15,-1.53) -- (5.15,-1.4);
\node[below=3pt] at (3.375,-1.53) {$S$: $n$ edges};

% The arrow describes the local graph operation, not a metric scaling.
\draw[->,>=latex,line width=.8pt] (5.68,0) -- (7.95,0);
\node[above=5pt] at (6.815,0) {replace $S$};

% After: n equal leaves at the original attachment vertex.
\begin{scope}[xshift=8.4cm]
  \coordinate (w) at (1.6,0);
  \node at (2.7,1.78) {$\widetilde T(l)$};
  \draw[edge] (w) -- (.55,.6) -- (.12,.6);
  \draw[edge] (w) -- (.55,-.6) -- (.12,-.6);
  \node at (-.05,.6) {$\cdots$};
  \node at (-.05,-.6) {$\cdots$};
  \node at (.62,-1.13) {unchanged};
  % Every drawn replacement edge has exactly the same geometric length.
  \foreach \angle in {34,11,-11,-34}{
    \draw[edge] (w) -- ++(\angle:2.55cm) node[vertex] {};
  }
  \node[lab] at (2.9,.98) {$l$};
  \node[lab] at (3.02,.38) {$l$};
  \node[lab] at (3.02,-.38) {$l$};
  \node[lab] at (2.9,-.98) {$l$};
  \node at (4.35,0) {$\vdots$};
  \node[vertex] at (w) {};
  \node[below=4pt] at (w) {$v$};
  \draw[line width=.4pt] (1.6,-1.64) -- (1.6,-1.77)
    -- (4.3,-1.77) -- (4.3,-1.64);
  \node[below=3pt] at (2.95,-1.77) {$n$ leaves of length $l$};
\end{scope}
\end{tikzpicture}
\caption{Star-to-leaves surgery. A pendant star $S$ with $n$ edges,
including the stem of length $l_1$ at $v$, is replaced by $n$ leaves
of common length $l$ attached at $v$. }
\label{fig:star-to-leaves-surgery}
\end{figure}
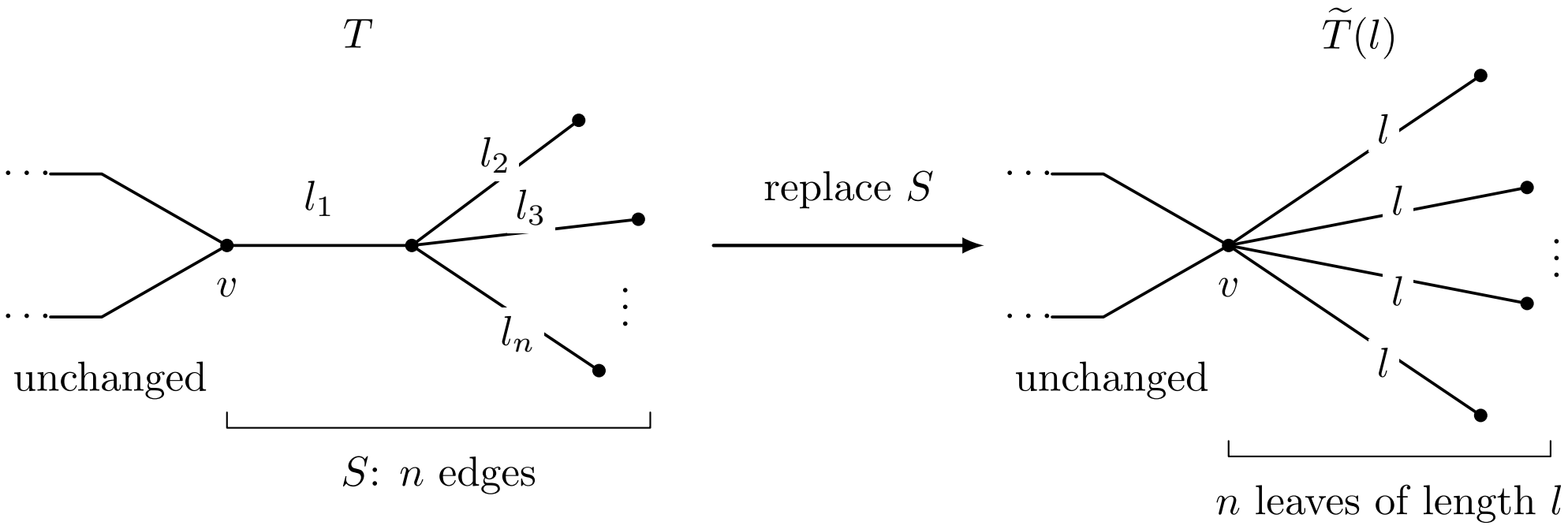

With these structural properties in hand, we can now come to the surgery argument. The following lemma will be used to replace pendant stars on which $\psi^{T}_{2}$ is non-zero and of constant sign. Figure \ref{fig:star-to-leaves-surgery} shows a graphical representation of the surgery.

\begin{lemma}[Star to leaves]\label{lem:startoleaves}
Let $S\subset T$ be a pendant star with $n$ edges, attached to $T$ at vertex $v$. Assume that there is an eigenfunction $\psi^{T}_{2}$ corresponding to $\lambda_{2}(T)$ which is of constant sign and not identically zero on $S$. Let $l>0$ and $\tilde{T}(l)$ be the tree obtained by replacing $S$ with $n$ leaves of length $l$. Then there is an $l>0$ such that
\begin{align}
	\lambda_{1}(\tilde{T}(l))&<\lambda_{1}(T),\label{eq:startoleaves1}\\
	\lambda_{2}(\tilde{T}(l))&=\lambda_{2}(T).\label{eq:startoleaves2}
\end{align}
\end{lemma}
\begin{proof}
Let $\psi^{S}_{i}$ be the restriction of $\psi^{T}_{i}$ to $S$ and
\begin{align}
	\alpha_{i}&=\frac{\partial\psi^{S}_{i}(v)}{\psi^{S}_{i}(v)}.
\end{align}
First observe that since by assumption $\psi^{S}_{2}$ is non-zero and has constant sign, by Lemma \ref{lem:signchange} we must have
\begin{align}
	\alpha_{1}&<\alpha_{2}.
\end{align}
Next, we claim that there is an $l>0$ such that $\psi^{T}_{2}$ remains an eigenfunction of $\tilde{T}(l)$. If we equip $v$ with a Robin condition with parameter $\alpha_{2}$, then $\lambda_{2}(T)$ is the ground state of $S$ with eigenfunction $\psi^{S}_{2}$. By Lemma \ref{lem:length}, there is an $l>0$ such that the star $S_{2}(\alpha_{2};l)$ with Robin parameter at the centre also has ground state eigenvalue $\lambda_{2}(T)$ and eigenfunction $\phi$. Let $T_{0}$ be the tree obtained by removing $S\setminus\{v\}$ from $T$ and equipping $v$ with a Robin parameter $\alpha_{1}$. Let $\tilde{T}(l)$ be the tree obtained from $T_{0}$ by attaching $S_{2}(\alpha_{1};l)$ at $v$. Note that in $\tilde{T}(l)$, $v$ has Robin parameter 0, i.e. a Neumann condition. Moreover, from the definition of $\alpha_{1}$, we have that $\lambda_{1}(T_{0})=\lambda_{1}(T)$. Since $\alpha_{1}<\alpha_{2}$, by Lemma \ref{lem:collapse} we have
\begin{align}
	\lambda_{0}(S_{2}(\alpha_{1};l))&<\lambda_{0}(S_{1}(\alpha_{1};\mbf{l}))=\lambda_{1}(T)=\lambda_{1}(T_{0}).
\end{align} 
Using \cite[Theorem 3.10]{berkolaiko_surgery_2019} with $k=2,\,r=1$ (note that the indices of eigenvalues start from 1 in that paper rather than 0), we deduce that
\begin{align}
	\lambda_{1}(\tilde{T}(l))&<\lambda_{1}(T),
\end{align}
proving \eqref{eq:startoleaves1}.

It remains to prove \eqref{eq:startoleaves2}. First we observe that $\lambda_{2}(T)$ remains an eigenvalue of $\tilde{T}(l)$ with the same multiplicity. Indeed, the function
\begin{align}
	\tilde{\psi}_{2}^{\tilde{T}(l)}(x)&=\begin{cases}
	\psi^{T}_{2}(x)&\quad x\in T\setminus S\\
	a\phi(x)&\quad x\in S_{2}(\alpha_{2};l)
	\end{cases},
\end{align}
where $a$ is chosen to enforce continuity at $v$, is an eigenfunction of $\tilde{T}(l)$ with eigenvalue $\lambda_{2}(T)$. Moreover, by the third statement of Lemma \ref{lem:schapotschnikow}, every function in the subspace of the eigenspace of $\lambda_{2}(T)$ complementary to $\psi_{2}$ vanishes identically on $S$, so these functions remain eigenfunctions of any tree obtained by changing $S$. Thus $\tilde{T}(l)$ has an eigenvalue equal to $\lambda_{2}(T)$ with the same multiplicity. To prove \eqref{eq:startoleaves1}, we need to show that this eigenvalue is in fact the second non-zero eigenvalue of $\tilde{T}(l)$, which we do by contradiction.

Assume that $\lambda_{2}(\tilde{T}(l))<\lambda_{2}(T)$ and let $\psi^{\tilde{T}(l)}_{i},\,i=1,2$ denote eigenfunctions corresponding to $\lambda_{i}(\tilde{T}(l)),\,i=1,2$. If $\psi^{\tilde{T}(l)}_{i}$ vanished identically on $S_{2}(\alpha_{1};l)$ then it would also be an eigenfunction of $T$, which is not possible. Moreover, if it vanishes at any point of $S_{2}(\alpha_{1};l)$, then it would be the ground state of an edge of length at most $l$ with Dirichlet condition at one vertex and Neumann at the other, but such a ground state is necessarily larger than $\lambda_{2}(T)$. Thus $\psi^{\tilde{T}(l)}_{i}$ must be non-zero and of constant sign on $S_{2}(\alpha_{1};l)$. We assume without loss that it is positive on $S_{2}(\alpha_{1};l)$ and let 
\begin{align}
	\beta_{i}&:=-\frac{\sum_{j}\partial_{j}\psi^{\tilde{T}(l)}_{i}(v)}{\psi^{\tilde{T}(l)}_{i}(v)}>0,
\end{align}
where the sum is over edges in $\tilde{T}(l)\setminus S_{2}(\alpha_{1};l)$ incident to $v$ and $\partial_{j}$ is the derivative along the $j$-th edge oriented away from $v$. Since we have assumed that $\lambda_{2}(\tilde{T}(l))<\lambda_{2}(T)$, we have
\begin{align}
	\beta_{1}\leq\beta_{2}&<\alpha_{2}.
\end{align}
In particular, the ground state $\mu_{i}$ of the pendant star $S_{1}(\beta_{i};\mbf{l})$ with Robin parameter $\beta_{i}$ at $v$ satisfies
\begin{align}
	\mu_{1}\leq\mu_{2}<\lambda_{2}(T).
\end{align}
Let $\chi_{i}$ denote the eigenfunction of $S_{1}(\beta_{i};\mbf{l})$ corresponding to $\mu_{i}$ and define
\begin{align}
	\tilde{\psi}^{T}_{i}(x)&=\begin{cases}
	\psi^{\tilde{T}(l)}_{i}(x)&\quad x\in\tilde{T}(l)\setminus S\\
	a_{i}\chi_{i}(x)&\quad x\in S
	\end{cases},
\end{align}
where $a_{i}$ is chosen such that $\tilde{\psi}^{T}_{i}$ is continuous at $v$. By construction, $\tilde{\psi}^{T}_{i}$ satisfies the Neumann condition at $v$ and we have
\begin{align}
	-\Delta\tilde{\psi}^{T}_{i}(x)&=\begin{cases}
	\lambda_{i}(\tilde{T}(l))\tilde{\psi}^{T}_{i}(x)&\quad x\in T\setminus S\\
	\mu_{i}\tilde{\psi}^{T}_{i}(x)&\quad x\in S
	\end{cases}.\label{eq:deltatildepsi}
\end{align}
To simplify notation we write
\begin{align}
	a_{i}&:=\lambda_{i}(\tilde{T}(l)),\\
	b_{i}&:=\mu_{i}.
\end{align}
Using \eqref{eq:deltatildepsi} we have
\begin{align}
	a_{1}(\tilde{\psi}^{T}_{1},\tilde{\psi}^{T}_{2})_{T\setminus S}+b_{1}(\tilde{\psi}^{T}_{1},\tilde{\psi}^{T}_{2})_{S}&=a_{2}(\tilde{\psi}^{T}_{1},\tilde{\psi}^{T}_{2})_{T\setminus S}+b_{2}(\tilde{\psi}^{T}_{1},\tilde{\psi}^{T}_{2})_{S},\label{eq:tildepsi1}
\end{align}
and
\begin{align}
	a_{i}(\tilde{\psi}^{T}_{i},1)_{T\setminus S}+b_{i}(\tilde{\psi}^{T}_{i},1)_{S}&=0,\qquad i=1,2,\label{eq:tildepsi2}
\end{align}
where $(\cdot,\cdot)_{G}$ denotes the inner product on $G\subset T$.

Now consider the subspace
\begin{align}
	A&=\textup{span}\{1,\tilde{\psi}^{T}_{1},\tilde{\psi}^{T}_{2}\}.
\end{align}
Let 
\begin{align}
	f&=c_{0}\psi^{T}_{0}+c_{1}\tilde{\psi}^{T}_{1}+c_{2}\tilde{\psi}^{T}_{2}.
\end{align}
Then using \eqref{eq:tildepsi1} we have
\begin{align}
	(-\Delta f,f)&=c^{2}_{1}\bigl(a_{1}(\tilde{\psi}^{T}_{1},\tilde{\psi}^{T}_{1})_{T\setminus S}+b_{1}(\tilde{\psi}^{T}_{1},\tilde{\psi}^{T}_{1})_{S}\bigr)\\
	&+c^{2}_{2}\bigl(a_{2}(\tilde{\psi}^{T}_{2},\tilde{\psi}^{T}_{2})_{T\setminus S}+b_{2}(\tilde{\psi}^{T}_{2},\tilde{\psi}^{T}_{2})_{S}\bigr)\\
	&+2c_{1}c_{2}\bigl(a_{2}(\tilde{\psi}^{T}_{1},\tilde{\psi}^{T}_{2})_{T\setminus S}+b_{2}(\tilde{\psi}^{T}_{1},\tilde{\psi}^{T}_{2})_{S}\bigr).
\end{align}
On the other hand, using \eqref{eq:tildepsi2} we have
\begin{align}
	a_{2}(f,f)_{T\setminus S}+b_{2}(f,f)_{S}&=(-\Delta f,f)+(a_{2}-a_{1})(c_{0}1+c_{1}\tilde{\psi}^{T}_{1},c_{0}1+c_{1}\tilde{\psi}^{T}_{1})_{T\setminus S}\\
	&+(b_{2}-b_{1})(c_{0}1+c_{1}\tilde{\psi}^{T}_{1},c_{0}1+c_{1}\tilde{\psi}^{T}_{1})_{S}\\
	&+c_{0}^{2}\bigl(a_{1}(1,1)_{T\setminus S}+b_{1}(1,1)_{S}\bigr).
\end{align}
Since $a_{2}\geq a_{1}$ and $b_{2}\geq b_{1}$, all the terms on the right-hand side are positive and we obtain
\begin{align}
	(-\Delta f,f)&\leq a_{2}(f,f)_{T\setminus S}+b_{2}(f,f)_{S},
\end{align}
and hence
 \begin{align}
 	\max_{f\in A}\frac{(-\Delta f,f)}{\|f\|^{2}}&\leq\max(a_{2},b_{2})<\lambda_{2}(T).
\end{align}
However, if $\textup{dim}A=3$, then the minmax principle gives
\begin{align}
	\lambda_{2}(T)&\leq\max_{fi\in A}\frac{(-\Delta f,f)}{\|f\|^{2}},
\end{align}
which is a contradiction. 

It remains to show that $\textup{dim}A=3$. First we observe that $\lambda_{1}(\tilde{T}(l))$ must be simple. If not, then by Lemma \ref{lem:schapotschnikow} we can find a corresponding eigenfunction that vanishes on an edge of $S_{2}$ and hence on the whole of $S_{2}$. Such an eigenfunction would also be an eigenfunction of $T$, a contradiction. Since $\lambda_{1}(\tilde{T}(l))$ is simple, we must have $\beta_{1}<\beta_{2}$ and hence $\mu_{1}<\mu_{2}$, where we recall that $\mu_{i}$ is the ground state of $S_{1}(\beta_{i};\mbf{l})$. On the leaves of $S_{1}$, we have
\begin{align}
	\tilde{\psi}^{T}_{i}(x)&=a_{i}\cos(\mu_{i}x),
\end{align}
so that $\tilde{\psi}^{T}_{2}$ is linearly independent of $\tilde{\psi}^{T}_{1}$ and $\psi^{T}_{0}$ (since the latter is the constant function). Thus $\textup{dim}A=3$.
\end{proof}

By using Lemma \ref{lem:collapse2} in place of Lemma \ref{lem:collapse}, we can obtain the following variant of the preceding lemma.
\begin{lemma}\label{lem:startoleaves2}
Let $S\subset T$ be a pendant star with $n$ edges and equilateral leaves attached to $T$ at vertex $v$. Assume that there is an eigenfunction $\psi^{T}_{2}$ corresponding to $\lambda_{2}(T)$ which is of constant sign and not identically zero on $S$. Let $l>0$ and $\tilde{T}(l)$ be the tree obtained by replacing $S$ with $n-1$ leaves of length $l$. Then there is an $l>0$ such that
\begin{align}
	\lambda_{1}(\tilde{T}(l))<\lambda_{1}(T),\\
	\lambda_{2}(\tilde{T}(l))=\lambda_{2}(T).
\end{align}
\end{lemma}
The proof is exactly the same as the proof of Lemma \ref{lem:startoleaves} up to replacing Lemma \ref{lem:collapse} with Lemma \ref{lem:collapse2}.

We can now prove the main result of this section, namely that maximisers satisfying \ref{assumption} must be star chains.
\begin{lemma}\label{lem:bristledchain}
Let $M\geq5$ and $T$ be a maximiser of $r(T)$ with $M$ edges and satisfying \textup{\ref{assumption}}. Then
\begin{align}
	T\in\mc{SC}(M).
\end{align}
\end{lemma}
\begin{proof}
Using Lemma \ref{lem:psi2z0}, let $\psi_{2}\equiv\psi^{T}_{2}$ be an eigenfunction that does not vanish at $z_{0}$ and changes sign at unique points $z_{L}\in T_{L},\,z_{R}\in T_{R}$. Thus there are paths $P_{L}\in T_{L},\,P_{R}\in T_{R}$ starting at $z_{0}$ and ending at zeros $z_{L}\in T_{L},\,z_{R}\in T_{R}$ of $\psi_{2}$. For every vertex $v\in P_{L}$ between $z_{0}$ and $z_{L}$, there are further subtrees $S_{i}$ disjoint from $P_{L}\setminus\{v\}$ on which $\psi_{1}$ and $\psi_{2}$ are non-zero and have constant sign. Consider one such subtree with a pendant star $S$; by Lemma \ref{lem:startoleaves} we can replace $S$ with leaves of suitable length such that the new tree $\tilde{T}$ satisfies
\begin{align}
	r(\tilde{T})&> r(T).
\end{align}
The new subtree will either consist entirely of leaves or contain another pendant star. By repeatedly applying Lemma \ref{lem:startoleaves}, we can replace the entire subtree with leaves. We apply this procedure to every vertex on $P_{L}$ between $z_{0}$ and $z_{L}$. 

Let $S_{L}$ denote the subtree rooted at $z_{L}$ and disjoint from $P_{L}\setminus\{z_{L}\}$. There are two cases to consider: either $z_{L}$ is in the interior of an edge, or $z_{L}$ is at a vertex. If $z_{L}$ is in the interior of an edge, we again apply Lemma \ref{lem:startoleaves} to all pendants stars in $S_{L}$ until we are left with a pendant star rooted at $z_{L}$. At this point we use the second variant of the star to leaves transform in Lemma \ref{lem:startoleaves2} to replace this pendant star with leaves at $z_{L}$. If $z_{L}$ is at a vertex, then there is at least one subtree in $S_{L}$ rooted at $z_{L}$ on which $\psi_{2}$ is not identically zero. On each such subtree, $\psi_{2}$ has constant sign by Lemma \ref{lem:psi2zeros}. Thus we can replace these subtrees by leaves using Lemma \ref{lem:startoleaves}.

Assume that there is a subtree $S\subset S_{L}$ rooted at $z_{L}$ on which $\psi_{2}$ vanishes identically. If all eigenfunctions corresponding to $\lambda_{2}(T)$ vanished identically on $S$, then we could lengthen any edge in $S$ while increasing $r(T)$ (recall that we assume \ref{assumption}). Thus there is at least one eigenfunction $\tilde{\psi}_{2}$ that does not vanish identically on the edge of $S$ containing $z_{L}$. For this eigenfunction we must have $\tilde{\psi}_{2}(z_{L})=0$, otherwise it would be the ground state of a leaf at $z_{L}$ with a finite Robin parameter and hence have eigenvalue strictly less that $\lambda_{2}(T)$. By Lemma \ref{lem:psi2zeros}, $\tilde{\psi}_{2}$ is non-zero and of constant sign on $S$. We can now use Lemma \ref{lem:startoleaves} to replace $S$ by leaves. 

Repeating these arguments for $T_{R}$, we are left with a star chain with a strictly larger value of $r(T)$. Moreover, inspecting the proof we see that the resulting star chain has an eigenfunction $\psi^{T}_{2}$ which vanishes at $z_{L}$ and $z_{R}$ and is strictly positive on the path between $z_{L}$ and $z_{R}$ containing $z_{0}$. Since $\psi^{T}_{2}$ vanishes at $z_{L}$ and $z_{R}$, the leaves at these vertices must have the same length.
\end{proof}

\section{Star Chains to Double Stars}\label{sec:4}
In this section we perform a different surgery to transform a star chain into a double star. First, let us fix some notation. For a star chain $T$ with $n+2$ chain vertices, let $v_{L}\equiv v_{0}$ and $v_{R}\equiv v_{n+1}$ denote the left- and right-most vertices, and let $v_{i},\,i=1,...,n$ denote the vertices in between, enumerated from the left. Let $a_{i},\,i=1,...,n+1$ denote the lengths of the edges between chain vertices. Let $l_{i},\,i=1,...,n$ denote the lengths of the leaves at $v_{i}$ (note that each leaf at $v_{i}$ has the same length by construction). Throughout this section, we assume the following:
\begin{enumerate}[label=(\roman*)]
\item the leaves at $v_{L}$ and $v_{R}$ have the same length;
\item $\lambda_{2}(T)$ has an eigenfunction $\psi^{T}_{2}$ that vanishes at $v_{L}$ and $v_{R}$ and is strictly positive in between.
\end{enumerate}
These are the star chains that result from the surgery in the previous section. Since $r(T)$ is invariant under a global scaling of the edge lengths, we can fix the leaves at $v_{L}$ and $v_{R}$ to have length 1. This means that $\lambda_{2}(T)=\pi/2$ and $l_{i}<1$ for $i=1,...,n$. Finally, let $T^{(i)}_{L}$ and $T^{(i)}_{R}$ denote the subtrees to the left and right of $v_{i}$ (including $v_{i}$).

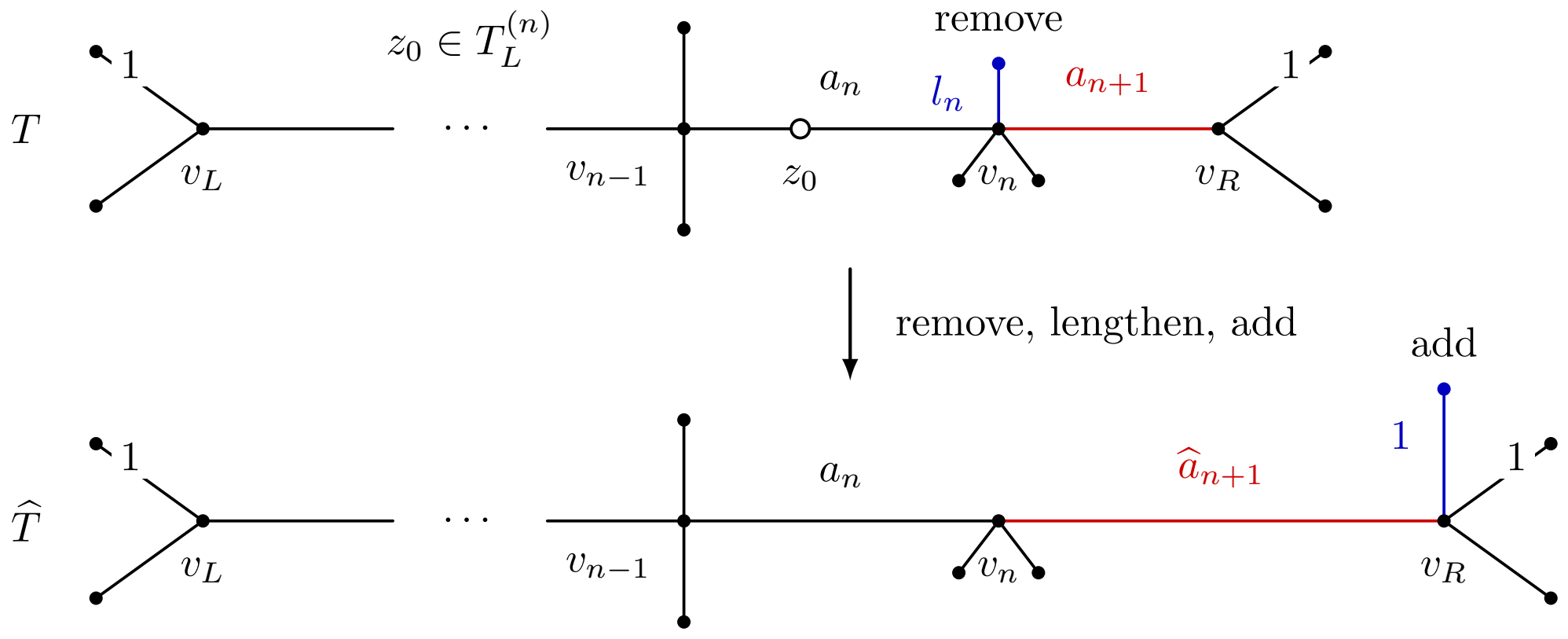
\begin{figure}[htbp]
\centering
\begin{tikzpicture}[
  x=1cm,y=1cm,font=\small,
  line cap=round,line join=round,
  edge/.style={line width=.7pt},
  lengthened/.style={edge,draw=red!80!black},
  relocated/.style={edge,draw=blue!75!black},
  vertex/.style={circle,fill=black,inner sep=0pt,minimum size=3.2pt},
  lab/.style={inner sep=2pt,fill=white}
]
\path[use as bounding box] (-.45,-3.00) rectangle (13.45,3.02);

% Before surgery: the red edge and blue leaf are visibly shorter than
% their counterparts below. Coordinates are schematic, not metric data.
\begin{scope}[yshift=1.65cm]
  \coordinate (L) at (1.25,0);
  \coordinate (P) at (5.3,0);
  \coordinate (N) at (7.95,0);
  \coordinate (R) at (9.8,0);
  \node at (-.24,0) {$T$};
  \draw[edge] (L) -- (2.85,0);
  \node at (3.5,0) {$\cdots$};
  \draw[edge] (4.15,0) -- (P);
  \draw[edge] (P) -- node[above=4pt] {$a_n$} (N);
  \draw[lengthened] (N) -- node[above=4pt,text=red!80!black] {$a_{n+1}$} (R);
  % Unit leaves at the two end vertices.
  \foreach \dy in {-.65,.65}{
    \draw[edge] (L) -- ++(-.9,\dy) node[vertex] {};
    \draw[edge] (R) -- ++(.9,\dy) node[vertex] {};
  }
  \node[lab] at (.64,.54) {$1$};
  \node[lab] at (10.41,.54) {$1$};
  % Representative leaves at the preceding chain vertex.
  \draw[edge] (P) -- ++(0,.85) node[vertex] {};
  \draw[edge] (P) -- ++(0,-.85) node[vertex] {};
  % Two unchanged l_n-leaves and the selected l_n-leaf above v_n.
  \draw[edge] (N) -- ++(-.335,-.436) node[vertex] {};
  \draw[edge] (N) -- ++(.335,-.436) node[vertex] {};
  \draw[relocated] (N) -- ++(0,.55) node[vertex,fill=blue!75!black] {};
  \node[left=4pt,text=blue!75!black] at (7.95,.30) {$l_n$};
  \node[above=4pt,text=black] at (7.95,.55) {remove};
  \foreach \p/\txt in {L/v_L,N/v_n,R/v_R}{
    \node[vertex] at (\p) {};
    \node[below=5pt] at (\p) {$\txt$};
  }
  \node[vertex] at (P) {};
  \node[below left=4pt] at (P) {$v_{n-1}$};
  % This is the old nodal point only: its position need not be preserved.
  \draw[fill=white,line width=.7pt] (6.28,0) circle (2.2pt);
  \node[below=5pt] at (6.28,0) {$z_0$};
  \node at (3.5,.76) {$z_0\in T_L^{(n)}$};
\end{scope}

\draw[->,>=latex,line width=.8pt] (6.7,.47) -- (6.7,-.47);
\node[right=7pt,text=black] at (6.7,0) {remove, lengthen, add};

% After surgery: unchanged vertices stay aligned vertically. The red
% edge is about twice as long; the blue leaf is now a unit leaf.
\begin{scope}[yshift=-1.65cm]
  \coordinate (L) at (1.25,0);
  \coordinate (P) at (5.3,0);
  \coordinate (N) at (7.95,0);
  \coordinate (R) at (11.7,0);
  \node at (-.24,0) {$\widehat T$};
  \draw[edge] (L) -- (2.85,0);
  \node at (3.5,0) {$\cdots$};
  \draw[edge] (4.15,0) -- (P);
  \draw[edge] (P) -- node[above=4pt] {$a_n$} (N);
  \draw[lengthened] (N) -- node[above=4pt,text=red!80!black] {$\widehat a_{n+1}$} (R);
  \foreach \dy in {-.65,.65}{
    \draw[edge] (L) -- ++(-.9,\dy) node[vertex] {};
    \draw[edge] (R) -- ++(.9,\dy) node[vertex] {};
  }
  \node[lab] at (.64,.54) {$1$};
  \node[lab] at (12.31,.54) {$1$};
  \draw[edge] (P) -- ++(0,.85) node[vertex] {};
  \draw[edge] (P) -- ++(0,-.85) node[vertex] {};
  \draw[edge] (N) -- ++(-.335,-.436) node[vertex] {};
  \draw[edge] (N) -- ++(.335,-.436) node[vertex] {};
  % The new leaf has unit length, matching the other endpoint leaves.
  \draw[relocated] (R) -- ++(0,1.11) node[vertex,fill=blue!75!black] {};
  \node[left=4pt,text=blue!75!black] at (11.7,.72) {$1$};
  \node[above=4pt,text=black] at (11.7,1.11) {add};
  \foreach \p/\txt in {L/v_L,N/v_n,R/v_R}{
    \node[vertex] at (\p) {};
    \node[below=5pt] at (\p) {$\txt$};
  }
  \node[vertex] at (P) {};
  \node[below left=4pt] at (P) {$v_{n-1}$};
\end{scope}
\end{tikzpicture}
\par\smallskip
{\small
$\displaystyle
 \cot\!\left(\frac{\pi\widehat a_{n+1}}{2}\right)
 =\cot\!\left(\frac{\pi a_{n+1}}{2}\right)
  -\tan\!\left(\frac{\pi l_n}{2}\right),
 \qquad \widehat a_{n+1}\geq a_{n+1}.
$\par}
\caption{Leaf relocation in a star chain. The case $z_0\in T_L^{(n)}$
is shown: remove one leaf of length $l_n$ from $v_n$, lengthen
$(v_n,v_R)$, and add a unit leaf at $v_R$. Red marks the connecting edge
being lengthened; blue marks the leaf before and after relocation.
If $z_0\in T_R^{(n)}$,
the new leaf is attached at $v_L$ instead, while the same edge
$(v_n,v_R)$ is lengthened. Other edges are unchanged.}
\label{fig:chain-leaf-surgery}
\end{figure}

The surgery is as follows: remove a leaf from $v_{n}$, lengthen $a_{n+1}$ to $\hat{a}_{n+1}$, and add a leaf of unit length to $v_{R}$ if $z_{0}\in T^{(n)}_{L}$ and $v_{L}$ if $z_{0}\in T^{(n)}_{R}$ (recall that $z_{0}$ is the unique zero of $\psi^{T}_{1}$). Here $\hat{a}_{n+1}$ is chosen such that the restriction of $\psi^{T}_{2}$ to $T^{(n)}_{L}$ can be extended to an eigenfunction of the new tree with the same eigenvalue $\pi/2$. If we parameterise $\psi^{T}_{2}$ on $(v_{n},v_{R})$ by $c\sin(\pi x)$, where $x$ measures the distance from $v_{R}$, then $\hat{a}_{n+1}$ is determined by
\begin{align}
	\cot\Bigl(\frac{\pi\hat{a}_{n+1}}{2}\Bigr)&=\cot\Bigl(\frac{\pi a_{n+1}}{2}\Bigr)-\tan\Bigl(\frac{\pi l_{n}}{2}\Bigr).
\end{align}
Note that this implies that
\begin{align}
	\hat{a}_{n+1}\geq a_{n+1},
\end{align}
with equality only if $l_{n}=0$, i.e. there are no leaves at $v_{n}$. Heuristically, by removing a leaf we are reducing the upward shift in the phase of the eigenfunction on $(v_{n},v_{n+1})$, so we should lengthen this edge to compensate. See Figure \ref{fig:chain-leaf-surgery} for a picture of this surgery.

Let $\hat{T}$ denote the tree obtained from $T$ by the above surgery. Consider the unique solution $\phi^{T}$ to $-\Delta\phi^{T}=k^{2}\phi^{T}$ on $T$ that satisfies all vertex conditions except those at the end of leaves at $v_{R}$ (relaxing the conditions at these endpoints guarantees the existence and uniqueness of such a solution for any $k\in\mathbb{R}$). Define $\theta_{j}(k)\in[-\pi/2,\pi/2]$ by
\begin{align}
	\cot\theta_{j}(k)&:=\frac{\partial_{x}\phi^{(v_{j},v_{j+1})}(0)}{\phi^{(v_{j},v_{j+1})}(0)},\qquad j=0,...,n,
\end{align}
where $\phi^{(v_{i},v_{i+1})}$ denotes the restriction of $\phi^{T}$ to the edge $(v_{i},v_{i+1})$. The Neumann condition at $v_{L}$ reads
\begin{align}
	(d(v_{L})-1)\cot(k-\pi/2)&=\cot(\theta_{0}(k)).
\end{align}
At $v_{j},\,j=1,...,n$ the Neumann condition reads
\begin{align}
	\cot(\theta_{j-1}(k)+ka_{j})&=(d(v_{j})-2)\tan(kl_{j})+\cot(\theta_{j}(k)).
\end{align}
At $v_{R}$ the final condition reads
\begin{align}
	\cot(\theta_{n}(k)+ka_{n+1})&=(d(v_{R})-1)\tan k.
\end{align}
Thus, the eigenvalue $\lambda_{1}(T)\equiv k_{1}^{2}(T)$ is given by the solution in $[0,\pi/2]$ to
\begin{align}
	\tan k&=f(k),
\end{align}
where
\begin{align}
	f(k)&=\frac{1}{d(v_{R})-1}\cot\Bigl(\cot^{-1}\Bigl(\cot\bigl(\theta_{n-1}(k)\bigr)-(d(v_{n})-2)\tan(kl_{n})\Bigr)+ka_{n+1}\Bigr).
\end{align}
Repeating this computation for $\hat{T}$, we find that $\lambda_{1}(\hat{T})=k_{1}^{2}(\hat{T})$ is determined by
\begin{align}
	\tan k&=\tilde{f}(k),
\end{align}
with
\begin{align}
	\tilde{f}(k)&=\frac{1}{d(v_{R})}\cot\Bigl(\cot^{-1}\Bigl(\cot\bigl(\theta_{n-1}(k)\bigr)-(d(v_{n})-3)\tan(kl_{n})\Bigr)+k\hat{a}_{n+1}\Bigr).
\end{align}
This is obtained from $f$ by the substitutions $d(v_{R})\mapsto d(v_{R})+1,\,d(v_{n})\mapsto d(v_{n})-1,\,a_{n+1}\mapsto\hat{a}_{n+1}$. Note that $\theta_{n-1}(k)$ is the same function in $f$ and $\tilde{f}$, since this is completely determined by $T^{(n-1)}_{L}$. The collection $\{\theta_{j}(k):j\in[n+1]\}$ is equivalent to the Titschmarch--Weyl $M$-function (see \cite[Section 5.3]{Kur_2023}). 

\begin{lemma}
For $j=0,...,n$, $\theta_{n}(k)$ is increasing on $[0,\pi/2]$.
\end{lemma}
\begin{proof}
Differentiating the Neumann condition at $v_{L}$ with respect to $k$ we obtain
\begin{align}
	-(d(v_{L})-1)(1+\cot^{2}(k-\pi/2))&=-(1+\cot^{2}(\theta_{0}(k)))\theta'_{0}(k),
\end{align}
and hence $\theta'_{0}(k)\geq0$. Differentiating the conditions at $v_{j},\,j=1,...,n$, we find
\begin{align}
	-(1+\cot^{2}(\theta_{j-1}(k)+ka_{j}))(\theta'_{j-1}(k)+ka_{j})&=l_{j}(d(v_{j})-2)(1+\tan^{2}(kl_{j}))\nonumber\\
	&-(1+\cot^{2}(\theta_{j}(k)))\theta'_{j}(k),
\end{align}
and hence $\theta'_{j}\geq0$ for $j=1,...,n$.
\end{proof}

\begin{lemma}
For all $k\in[0,k_{1}(T)]$ we have
\begin{align}
	\tilde{f}(k)&\leq f(k),
\end{align}
with equality only if $l_{n}=0$.
\end{lemma}
\begin{proof}
Define
\begin{align}
	g(x;a,b)&:=\cot\Bigl(\cot^{-1}(a+x)+b\Bigr),
\end{align}
so that 
\begin{align}
	f(k)&=\frac{1}{d(v_{R})-1}g\bigl(0;\cot(\theta_{n-1}(k))-(d(v_{n})-2)\tan(kl_{n}),ka_{n+1}\bigr),\\
	\tilde{f}(k)&=\frac{1}{d(v_{R})}g\bigl(\tan(kl_{n});\cot(\theta_{n-1}(k))-(d(v_{n})-2)\tan(kl_{n}),k\hat{a}_{n+1}\bigr).
\end{align}
For $b\geq0$ and $\cot^{-1}(a+x)+b\in[0,\pi/2]$, we have
\begin{align}
	\partial_{x}g(x;a,b)&=\frac{1+\cot^{2}\bigl(\cot^{-1}(a+x)+b\bigr)}{1+(a+x)^{2}}\\
	&\leq1,
\end{align}
and so
\begin{align}
	g(x;a,b)&\leq g(0;a,b)+x,
\end{align}
when $x\geq0$ and $\cot^{-1}(a+x)+b\in[0,\pi/2]$. In terms of $\tilde{f}$, this becomes
\begin{align}
	\tilde{f}(k)&\leq\frac{1}{d(v_{R})}\cot\Bigl(\cot^{-1}\Bigl(\cot(\theta_{n-1}(k))-(d(v_{n})-2)\tan(kl_{n})\Bigr)+k\hat{a}_{n+1}\Bigr)+\frac{\tan(kl_{n})}{d(v_{R})}.
\end{align}
Since $x\mapsto\cot(x)$ is decreasing in $x\geq0$ and $\hat{a}_{n+1}\geq a_{n+1}$, we have
\begin{align}
	\tilde{f}(k)&\leq\frac{1}{d(v_{R})}\cot\Bigl(\cot^{-1}\Bigl(\cot(\theta_{n-1}(k))-(d(v_{n})-2)\tan(kl_{n})\Bigr)+ka_{n+1}\Bigr)+\frac{\tan(kl_{n})}{d(v_{R})}\\
	&=\frac{d(v_{R})-1}{d(v_{R})}f(k)+\frac{\tan(kl_{n})}{d(v_{R})}\\
	&=f(k)+\frac{\tan(kl_{n})-f(k)}{d(v_{R})}.
\end{align}

We need to show that $\tan(kl_{n})\leq f(k)$ for $k\leq k_{1}(T)$. First observe that $k\mapsto f(k)$ is decreasing in $k\in[0,\pi/2]$. Indeed, $x\mapsto\cot^{-1}(x)$ is decreasing in $x\geq0$, while $\theta_{n-1}(k)$ is increasing, hence
\begin{align}
	\cot^{-1}\Bigl(\cot(\theta_{n-1}(k))-(d(v_{n})-2)\tan(kl_{n})\Bigr)+ka_{n+1}
\end{align}
is increasing. Second, at $k=k_{1}(T)$ we have $f(k_{1}(T))=\tan k_{1}(T)\geq\tan(k_{1}(T)l_{n})$ since $l_{n}\leq 1$. Hence for $k\in[0,k_{1}(T)]$ we have
\begin{align}
	f(k)&\geq f(k_{1}(T))\\
	&=\tan(k_{1}(T))\\
	&\geq\tan(k_{1}(T)l_{n})\\
	&\geq\tan(kl_{n}),
\end{align}
where the final inequality follows because $x\mapsto\tan x$ is increasing in $[0,\pi/2]$.
\end{proof}

From this we obtain
\begin{corollary}
We have
\begin{align}
	\lambda_{1}(\hat{T})&\leq\lambda_{1}(T),
\end{align}
with equality only if $l_{n}=0$.
\end{corollary}
\begin{proof}
Assume that $\lambda_{1}(\hat{T})>\lambda_{1}(T)$. Since $\tan k$ is increasing on $[0,\pi/2]$, we have
\begin{align}
	\tilde{f}(k_{1}(\hat{T}))&=\tan k_{1}(\hat{T})>\tan k_{1}(T)=f(k_{1}(T))\geq \tilde{f}(k_{1}(T)),
\end{align}
which contradicts the fact that $\tilde{f}(k)$ is decreasing.
\end{proof}

We can now prove the main result of this section.
\begin{lemma}\label{lem:doublestars}
Let $T$ be a star chain with $M\geq5$ edges such that the leaves at $v_{L}$ and $v_{R}$ have unit length. Then there is a double star $\hat{T}$ with $M$ edges such that
\begin{align}
	r(\hat{T})&\geq r(T),
\end{align}
with equality only if $T=\hat{T}$.
\end{lemma}
\begin{proof}
Using the surgery in this section, we successively transform leaves at interior vertices $v_{i}$ into leaves of unit length at $v_{L}$ or $v_{R}$. At the end of this procedure we have a double star $\hat{T}$. Since $\lambda_{1}(T)$ is non-increasing at each step, we have $\lambda_{1}(\hat{T})\leq\lambda_{1}(T)$ with equality only if $T$ is left unchanged. Moreover, since $\hat{T}$ has leaves of unit length and an eigenfunction that vanishes at $z_{L}$ and $z_{R}$ and is positive in between, the length of $(z_{L},z_{R})$ is 2. This implies that
\begin{align}
	\lambda_{2}(\hat{T})&=\lambda_{2}(T)=\frac{\pi}{2}.
\end{align}
Indeed, if this were not the case, then the two zeros of $\psi^{\hat{T}}_{2}$ would have to lie in the interior of the edge $(z_{L},z_{R})$, but then the distance between these zeros is less than 2 and so the corresponding eigenvalue greater than $\pi/2$.

Thus
\begin{align}
	r(\hat{T})&\geq r(T).
\end{align}
Equality can only occur if all internal leaves have length zero, i.e. if $T$ is already a double star.
\end{proof}

\section{Proof of Theorem \ref{thm}}\label{sec:5}
First assume that $T$ satisfies \ref{assumption}. By Lemma \ref{lem:bristledchain}, the maximisers of $r(T)$ are star chains such that the leaves at each vertex have the same length (but leaves at different vertices may have different lengths). Moreover, the proof of Lemma \ref{lem:bristledchain} shows that there is an eigenfunction $\psi^{T}_{2}$ corresponding to $\lambda_{2}(T)$ with exactly two zeros, at the left-most and right-most vertices of the chain, i.e. at $v_{L}$ and $v_{R}$. This implies that the leaves at $v_{L}$ have the same length as those at $v_{R}$. We can scale all lengths such that the leaves at $v_{L}$ and $v_{R}$ have unit length, i.e. such that $\lambda_{2}(T)=\pi/2$. Now we apply Lemma \ref{lem:doublestars} to show that $T$ must be a double star. Since there is an eigenfunction corresponding to $\lambda_{2}$ that vanishes at $v_{L}$ and $v_{R}$, the edge $(v_{L},v_{R})$ has length 2. By the following lemma, we show that $T$ must be a balanced double star.

\begin{lemma}\label{lem:doublestar}
Let $T$ be a double star such that $(v_{L},v_{R})$ has length 2 and all leaves have length 1. Then
\begin{align}
	r(T)&\leq\frac{\pi^{2}}{4}\Biggl(\tan^{-1}\Biggl(\sqrt{\frac{M+1}{2\lfloor(M-1)/2\rfloor\lceil(M-1)/2\rceil+M-1}}\Biggr)\Biggr)^{-2},\label{eq:r}
\end{align}
with equality if and only if
\begin{align}
	d(v_{L})&=\Bigl\lceil\frac{M+1}{2}\Bigr\rceil,\label{eq:d}
\end{align}
where $d(v_{L})$ is the degree of $v_{L}$.
\end{lemma}
\begin{proof}
Let $a$ denote the distance of the zero of $\psi^{T}_{1}$ to $v_{L}$ and write $d\equiv d(v_{L})$. $\lambda_{1}(T)=k^{2}_{1}(T)$ and $a$ are determined by
\begin{align}
	(d-1)\tan(k_{1}(T)a)\tan(k_{1}(T))&=1,\label{eq:lambda_1}\\
	(M-d)\tan(k_{1}(T)(2-a))\tan(k_{1}(T))&=1,\label{eq:lambda_2}
\end{align}
where $d:=d(v_{L})$. Multiplying the two equations together we find
\begin{align}
	f(k_{1}(T);d,a)&=1,
\end{align}
where
\begin{align}
	f(k;d,a)&=(d-1)(M-d)\tan(ka)\tan(k(2-a))\tan^{2}(k)
\end{align}
Clearly we have
\begin{align}
	f(k;d,a)&\leq f\Bigl(k;\Big\lceil\frac{M+1}{2}\Big\rceil,a\Bigr).
\end{align}
Thus $k_{1}(T)$ is minimised and hence $r(T)$ maximised when \eqref{eq:d} holds. Solving \eqref{eq:lambda_1} and \eqref{eq:lambda_2} for this choice of $d$ we obtain \eqref{eq:r}.
\end{proof}

We can now remove the assumption \ref{assumption}, since if $T$ does not satisfy \ref{assumption} then $r(T)=r(\hat{T})$ for a $\hat{T}$ satisfying \ref{assumption} with strictly fewer edges than $M$. Since the right hand side of \eqref{eq:r} is strictly decreasing in $M$, such a $\hat{T}$ will have a lower $r(\hat{T})$ than the balanced double star with $M$ edges. 

\section*{Acknowledgements} A.M. was supported by the Royal Society grant number URF$\backslash$R$\backslash$221017. M.O. was supported by the Royal Society grant number RF/ERE/210051 and the ERC Advanced Grant ``RMTBeyond" No. 101020331. 

\section*{AI Statement}
The paper was written by the authors. An LLM was used only for proofreading and generating the figures.


\begin{thebibliography}{10}

\bibitem{ashbaugh_proof_1991}
Mark S. Ashbaugh and Rafael D. Benguria.
\newblock{Proof of the Payne--P\'{o}lya--Weinberger conjecture.}
\newblock{\emph{Bulletin (New Series) of the American Mathematical Society}, 25(1):19-29, 1991}

\bibitem{ashbaugh_universal_1993}
Mark S. Ashbaugh and Rafael D. Benguria.
\newblock{Universal bounds for the low eigenvalues of Neumann Laplacians in $N$ dimensions.}
\newblock{\emph{SIAM J. Math. Anal.} 24(3):557-570, 1993}

\bibitem{bandlevy_gap_2017}
Ram Band and Guillaume L\'evy. 
\newblock{Quantum graphs which optimize the spectral gap.}
\newblock{\emph{Annales Henri Poincar\'e}, 18(10):3268-3323, 2017.}

\bibitem{berkolaiko_surgery_2019}
Gregory Berkolaiko, James B. Kennedy, Pavel Kurasov and Delio Mugnolo.
\newblock{Surgery principles for the spectral analysis of quantum graphs.}
\newblock{\emph{Transactions of the American Mathematical Society}, 372(7):5153-5197, 2019.}

\bibitem{berkolaiko_dependence_2011}
Gregory Berkolaiko and Peter Kuchment.
\newblock{Dependence of the spectrum of a quantum graph on vertex conditions and edge lengths.}
\newblock{In ``Spectral Geometry", \emph{Proceedings of Symposia in Pure Mathematics}, 84, 2012.}

\bibitem{friedlander_extremal_2005}
Leonid Friedlander.
\newblock{Extremal properties of eigenvalues for a metric graph.}
\newblock{\emph{Annales de l'Institut Fourier}, 55(1):199-211, 2005.}

\bibitem{HJK2026}
Evans M. Harrell II, Gabriel Jorge Ramos and James B. Kennedy.
\newblock{Bounds on eigenvalue ratios of quantum graph Laplacians.}
\newblock{arXiv:2603.26172}

\bibitem{KKMM_2016}
J. B. Kennedy, P. Kurasov, G. Malenov\'a, and D. Mugnolo.
\newblock{On the spectral gap of a quantum graph.}
\newblock{\emph{Annales Henri Poincar\'e}, 17(9):1-35, 2016.}

  \bibitem{KS97}
  T. Kottos and U. Smilansky,
  Quantum Chaos on Graphs,
  Physical Review Letters. 79 {\bf 24} (1997) 4794--4797.

  \bibitem{KS99}
  T. Kottos and U. Smilansky,
Periodic orbit theory and spectral statistics for quantum graphs,
Annals of Physics {\bf 274}
(1999)76--124.

\bibitem{Kur_2023}
P. Kurasov.
\newblock{Spectral Geometry of Graphs.}
\newblock {\emph{Operator Theory Advances and Applications} 293, Birkh\"auser, Berlin, 2024.}

\bibitem{Nic87}
S. Nicaise, Spectre des r\'{e}seaux topologiques finis, \emph{Bull. Sci. Math.
  (2)} \textbf{111} (1987), 401--413.

\bibitem{payne_ratio_1955}
L. E. Payne, G. P\'{o}lya and H. F. Weinberger.
\newblock{On the Ratio of Consecutive Eigenvalues.}
\newblock{\emph{Journal of Mathematical Physics}, 35:1, 09 1955}

\bibitem{Roh_2016}
J. Rohleder.
\newblock{Eigenvalue estimates for the laplacian on a metric tree.}
\newblock{\emph{Proc. Amer. Math. Soc}, 145(5):2119-2129, 2017}

\bibitem{Roth84}
J.~-P. Roth
Le spectre du laplacien sur un graphe 
Lecture Notes in Math. {\bf 1096}, Springer, Berlin, pp. 521--539, 1984.

\bibitem{schapotschnikow_eigenvalue_2006}
Philipp Schapotschnikow.
\newblock{Eigenvalue and nodal properties on quantum graph trees.}
\newblock{\emph{Waves in Random and Complex Media}, 16(3):167-178, 2006.}

\bibitem{tang_sharp_2026}
Quanyu Tang and Haiqi Zhang.
\newblock{Sharp ratios for low-index Neumann eigenvalues on convex domains.}
\newblock{arXiv:2607.05388}

\bibitem{yang_double_2014}
Zhen-Hang Yang, Yu-Ming Chu and Xiao-Jing Tao.
\newblock{A double inequality for the trigamma function and its applications.}
\newblock{\emph{Abstract and Applied Analysis}, 2014:1-9, 2014.}

\end{thebibliography}
\end{document}